\documentclass[12pt,a4paper]{amsart}
\usepackage{polyglossia}
\setmainlanguage{english}
\usepackage{config}
\usepackage[style=alphabetic,backend=biber,maxbibnames=6,autolang=other]{biblatex}
\usepackage{csquotes}
\DeclareDelimFormat{finalnamedelim}{\addcomma\space}

\begin{document}
\title{Representing systems in the Drury--Arveson space}
\author{Timur Batenev}
\address{Faculty of Mathematics and Mechanics, Saint Petersburg State University,
Saint Petersburg, 198504, Russia}
\email{tbatenev00@gmail.com}

\keywords{Drury--Arveson space, reproducing kernel, representing system}

\begin{abstract}
We construct representing systems of reproducing kernels in the Drury--Arveson space of two variables. Our construction
is based on discretization of an integral representation of functions over the unit sphere.
\end{abstract}

\maketitle

A family $\{f_n\}$ in a topological vector space $X$ is called a \emph{representing system} if every element $f\in X$ can be represented
as a convergent series $f=\sum_n c_n f_n$. In a reproducing kernel Hilbert space, families of reproducing kernels are natural candidates for representing systems. However, completeness alone does not guarantee the existence of such expansions.

It is well known that a system of Cauchy kernels in the Hardy space $H^2$ is either complete or minimal and hence cannot be a basis or a frame in the sense of Duffin and Schaeffer.
In 2018, E. Fricain, L.\, H.~Khoi, and P. Lef\`evre \cite{FKL18} asked whether there exist representing systems of Cauchy kernels in $H^2$ and, if so, how to construct them explicitly.
Later that year, K.\,S.~Speransky and P.\,A.~Terekhin \cite{ST18} answered this question using the generalized frames introduced by P.\,A.~ Terekhin in \cite{Ter09}.
K.\,S.~Speransky and P.\,A.~Terekhin consider the set
$$
\Lambda=\{\lambda_{k,j}=r_k e^{2\pi i j/n_k}: k\ge 1,\ 1\le j\le n_k\},
$$
where $r_k\to 1$. If there are constants $A,B>0$ such that $A\le n_k(1-r_k)\le B$ for all $k$, then the system of Cauchy kernels $\{(1-\bar \lambda z)^{-1}\}_{\lambda \in \Lambda}$, taken in lexicographic order,
is a representing system in $H^2$. Speransky later extended this result to the bidisk $\D^2$ in \cite{Spe19}.

The Drury--Arveson space $H^2_d$ is a multivariable analogue of the Hardy space on the unit ball and plays an important role in Pick interpolation theory \cite{Har22}. We construct representing systems
of reproducing kernels in $H^2_2$ using the discretization method proposed by A.\,D.~Baranov and the author in \cite{BB23}. The same construction works for any $d$,
but we restrict attention to two variables to keep the formulas simple.

Recall that the \emph{Drury--Arveson space} $H_2^2$
is the space of analytic functions on the unit ball $$\mathbb{B}^2=\{z=(z_1,z_2)\in \C^2: |z_1|^2+|z_2|^2 < 1\}$$ with reproducing kernel
    $$k_\zeta(z)=\frac{1}{1-\langle z, \zeta\rangle}
    =\sum\limits_{m,n \ge 0} \frac{\bar{\zeta}_1^m \bar{\zeta}_2^n}{\beta_{m,n}}z_1^mz_2^n,$$
where $\langle z, \zeta\rangle=z_1 \bar \zeta_1+z_2\bar \zeta_2$ is the standard inner product on $\C^2$ and $\beta_{m,n}=m!n!/(m+n)!.$

For $f(z)=\sum\limits_{m,n \ge 0} a_{m,n} z_1^m z_2^n \in H^2_2$, the norm is given by
$\|f\|^2= \sum\limits_{m,n \ge 0} |a_{m,n}|^2 \beta_{m,n}.$
We denote the unit sphere by $\mathbb{S}=\{|z_1|^2+|z_2|^2=1\}$ and Lebesgue surface measure on $\mathbb{S}$ by $dS$.

\begin{Lemma}
    Let $f=\sum\limits_{m,n \ge 0} a_{m,n} z_1^m z_2^n \in H^2_2$. Then for $0<r<1$ we have
    $$f(rz)=\int\limits_{\mathbb{S}} F_r(\zeta)k_{\zeta}(z)dS(\zeta),$$
    where $F_r(z)=\sum\limits_{m,n \ge 0} r^{m+n}a_{m,n}(m+n+1) z_1^m z_2^n/(2\pi^2)$.

    Moreover, $F_r \in H^2_2$ and $$\displaystyle \|F_r\|^2 \le \frac{1}{(2\pi^2)^2} \omega^2(r)\|f\|^2,$$
     where $\omega(r)=\sup\limits_{m,n \ge 0}\{r^{(n+m)}(m+n+1)\}$.
\end{Lemma}

This follows immediately from the orthogonality of the monomials $z_1^m z_2^n$ in $L^2(\mathbb{S},dS)$ and the identity
$\displaystyle\int\limits_{\mathbb{S}} |\zeta_1|^{2m}|\zeta_2|^{2n} dS(\zeta)=2\pi^2\frac{m!n!}{(m+n+1)!}$.

Note that $\omega(r)=1$ for $r\leq e^{-1}$ and
$\omega(r)\leq(-e r\log r)^{-1}\le (1-r)^{-1}$ for $r\in(e^{-1}, 1)$.

We use the following parameters in the construction of the representing system.
\begin{itemize}
    \item $k, N_k, M_k \in \N$, $\rho_k >0$; 
    \item Measurable sets $E_{k,j} \subset \mathbb{S}$, $j=1,\dots,N_k$, such that
    $\bigcup\limits_{j=1}^{N_k} E_{k, j}=\mathbb{S}$, $\text{diam } E_{k,j}\le \rho_k$, and
    $E_{k,j_1} \cap E_{k,j_2}= \varnothing$ whenever $j_1 \neq j_2$;
    \medskip
    \item $R_k \in(0,1)$ and $R_{k,l} \in (0,1)$, $l=1,\dots, M_k$, with
    $R_{k,1} <R_{k,2}<\dots < R_{k, M_k} =  R_k$;
    \medskip
    \item $\xi^{k,j} \in E_{k,j}$ and $w_{k, l, j} = R_{k,l} \xi^{k, j}$.
\end{itemize}
Finally, let
$\Lambda = \{w_{k, l, j} :\ 1\le l \le M_k, 1\le j\le N_k, k\in\N\}$ and order the points lexicographically, starting with
 $w_{1, 1, 1}, w_{1, 1, 2},\dots,w_{1, 1, N_1},w_{1, 2, 1},\dots, w_{1, M_1, N_1}, w_{2, 1, 1},\dots$.

\begin{Theorem}
  Suppose that $R_{k, 1} \to 1$, $\sigma \in (0,1/4)$, and
$$
\rho_k (1-R_k)^{-2} \le \sigma, \qquad
(1-R_k)^{-1} = O(M_k).
$$
Then $\{k_\lambda\}_{\lambda\in\Lambda}$ is a representing system in $H^2_2$.
\end{Theorem} 

\begin{proof}
    By the lemma, for each $r<R_{k,1}$ we have
$$
f(rz) = \frac{1}{M_k} \sum_{l=1}^{M_k} \int_ \mathbb{S} F_{r/R_{k,l}} (\zeta) k_{R_{k,l} \zeta}(z) dS(\zeta).
$$
Consider the discretization
$$
S_k(z) = \frac{1}{M_k} \sum_{l=1}^{M_k} \sum_{j=1}^{N_k} 
\bigg(\int_{E_{k,j}} F_{r/R_{k,l}} (\zeta) dS(\zeta)\bigg) k_{w_{k,l,j}}(z).
$$

We describe the first step of the approximation. Fix $k$ and suppress this index, writing
$R, R_l, w_{l,j}, M, N$ in place of $R_k, R_{k,l}, w_{k,l,j}, M_k, N_k$.
Recall that $R_1<\dots < R_M = R$ and assume that $r < R_1^2$.
Then
$$
f(rz) - S(z)  =  \frac{1}{M} \sum_{l=1}^{M} \sum_{j=1}^{N} 
\int_{E_j}  F_{r/R_{l}} (\zeta) \big(k_{R_l \zeta} (z) - k_{w_{l,j}}(z)\big)
dS(\zeta) = \sum_{m,n}^\infty c_{m,n} z_1^mz_2^n,
$$
where
$$
c_{m,n} =  \frac{1}{M\beta_{m,n}} \sum_{l=1}^{M} \sum_{j=1}^{N} 
\int_{E_j}  \big( R_l^{m+n}\bar \zeta_1^m \bar\zeta_2^n - R^{m+n}_l (\bar\xi_1^j)^m (\bar\xi_2^j)^n\big) F_{r/R_{l}}(\zeta) dS(\zeta).
$$
Set
\begin{align*}
    E_j^1=&\{(\zeta_1,\zeta_2) \in E_j:|\zeta_1|^2+|\xi_2^j|^2\leq 1\}, \\
    E_j^2=&\{(\zeta_1,\zeta_2) \in E_j:|\zeta_2|^2+|\xi_1^j|^2\leq 1\}.
\end{align*}
Since $|\zeta_1|^2+|\zeta_2|^2+|\xi_1^j|^2+|\xi_2^j|^2=2$, we have
$E_j \subset E_j^1 \cup E_j^2$.
Since $w_{l,j} = R_l \xi^j$ and $\xi^j \in E_j$, for every $\zeta \in E_j^1$ we obtain
$$
\big| R_l^{m+n}\bar \zeta_1^m \bar\zeta_2^n - R^{m+n}_l (\bar\xi_1^j)^m (\bar\xi_2^j)^n\big|$$
$$\le \rho R_l^{m+n}\bigg(|\zeta_1|^m\sum\limits_{s=0}^{n-1}|\zeta_2|^{n-1-s}|\xi_2^j|^{s}+
|\xi_2^j|^n\sum\limits_{s=0}^{m-1}|\zeta_1|^{m-1-s}|\xi_1^j|^{s}\bigg),
$$
whereas for every $\zeta \in E_j^2$ we have
$$
\big| R_l^{m+n}\bar \zeta_1^m \bar\zeta_2^n - R^{m+n}_l (\bar\xi_1^j)^m (\bar\xi_2^j)^n\big|$$
$$\le \rho R_l^{m+n}\bigg(|\zeta_2|^n\sum\limits_{s=0}^{m-1}|\zeta_1|^{m-1-s}|\xi_1^j|^{s}+
|\xi_1^j|^m\sum\limits_{s=0}^{n-1}|\zeta_2|^{n-1-s}|\xi_2^j|^{s}\bigg).
$$
Set $$\phi_{m,n}(\zeta, \xi^j) = \bigg(|\zeta_1|^m\sum\limits_{s=0}^{n-1}|\zeta_2|^{n-1-s}|\xi_2^j|^{s}+
|\xi_2^j|^n\sum\limits_{s=0}^{m-1}|\zeta_1|^{m-1-s}|\xi_1^j|^{s}\bigg),$$
$$\psi_{m,n}(\zeta, \xi^j)= \bigg(|\zeta_2|^n\sum\limits_{s=0}^{m-1}|\zeta_1|^{m-1-s}|\xi_1^j|^{s}+
|\xi_1^j|^m\sum\limits_{s=0}^{n-1}|\zeta_2|^{n-1-s}|\xi_2^j|^{s}\bigg).$$
Then
$$
|c_{m,n}|^2 \le  \bigg(\sum_{l=1}^{M} \sum_{j=1}^{N} \frac{\rho R_l^{m+n}}{M\beta_{m,n}}
\bigg (\int_{E_j^1} \phi_{m,n}(\zeta, \xi^j) |F_{r/R_{l}}(\zeta)| dS(\zeta)$$
$$+\int_{E_j^2} \psi_{m,n}(\zeta, \xi^j) |F_{r/R_{l}}(\zeta)| dS(\zeta)\bigg)\bigg)^2$$

\begin{align*}
    \le   \frac{2\rho^2}{M}\sum_{l=1}^{M}  \bigg(\sum_{j=1}^{N} \bigg(\frac{ R_l^{m+n}}{\beta_{m,n}} \bigg)^2
\int_{E_j^1} \phi^2_{m,n}(\zeta, \xi^j)dS(\zeta) \bigg(\sum\limits_{j=1}^{N}\int_{E_j^1} |F_{r/R_{l}}(\zeta)|^2 dS(\zeta)\bigg) \\
 +\sum_{j=1}^{N} \bigg(\frac{ R_l^{m+n}}{\beta_{m,n}} \bigg)^2\int_{E_j^2} \psi^2_{m,n}(\zeta, \xi^j)dS(\zeta) \bigg(\sum\limits_{j=1}^{N}\int_{E_j^2}|F_{r/R_{l}}(\zeta)|^2 dS(\zeta)\bigg)\bigg).
\end{align*}
Consequently,
\begin{align*}
    &\|f_r - S\|^2  = \sum_{m,n}^\infty |c_{m,n}|^2 \beta_{m,n} \\
    \le & \frac{2 \rho^2}{M}\sum_{l=1}^{M} \bigg(\sum_{j=1}^{N}\int_{E_j^1}\sum\limits_{m,n} \frac{ R_l^{2(m+n)}}{\beta_{m,n}} \phi^2_{m,n}(\zeta, \xi^j)dS(\zeta) \int_{\cup_j E^1_j} |F_{r/R_{l}}(\zeta)|^2 dS(\zeta) \\
    +&\sum_{j=1}^{N}\int_{E_j^2} \sum\limits_{m,n} \frac{ R_l^{2(m+n)}}{\beta_{m,n}}\psi^2_{m,n}(\zeta, \xi^j)dS(\zeta) \int_{\cup_j E^2_j}|F_{r/R_{l}}(\zeta)|^2 dS(\zeta)\bigg) \\ 
    \le & \frac{2 \rho^2}{M}\sum_{l=1}^{M}\int_{\mathbb{S}}|F_{r/R_{l}}(\zeta)|^2 dS(\zeta) 
    \cdot\bigg(\sum_{j=1}^{N}\int_{E_j^1}\sum\limits_{m,n} \frac{ R_l^{2(m+n)}}{\beta_{m,n}} \phi^2_{m,n}(\zeta, \xi^j)dS(\zeta) \\ 
    +&\sum_{j=1}^{N}\int_{E_j^2} \sum\limits_{m,n} \frac{ R_l^{2(m+n)}}{\beta_{m,n}}\psi^2_{m,n}(\zeta, \xi^j)dS(\zeta)\bigg).
\end{align*}
We estimate the first term as follows.
\begin{align*}\sum\limits_{m,n} \frac{ R_l^{2(m+n)}}{\beta_{m,n}}\phi^2_{m,n}(\zeta, \xi^j) 
&\le 2\sum\limits_{m,n} \frac{ R_l^{2(m+n)}}{\beta_{m,n}}\bigg(n|\zeta_1|^{2m}\sum\limits_{s=0}^{n-1}|\zeta_2|^{2(n-1-s)}|\xi_2^j|^{2s}\\
&+ m|\xi_2^j|^{2n}\sum\limits_{s=0}^{m-1}|\zeta_1|^{2(m-1-s)}|\xi_1^j|^{2s}\bigg).
\end{align*}
Both series are of the form
$$
\sum\limits_{m,n} \frac{ R_l^{2(m+n)}}{\beta_{m,n}}na^{2m}
\sum\limits_{s=0}^{n-1}(1-a^2)^{n-1-s}b^{2s},
\qquad a^2+b^2\leq 1.
$$
For fixed $a$, the sum is nondecreasing in $b^2$, so it suffices to consider the case $b^2=1-a^2$. Evaluating the series explicitly, we obtain
\begin{align*}
\sum\limits_{m,n} \frac{ R_l^{2(m+n)}}{\beta_{m,n}}na^{2m}
&\sum\limits_{s=0}^{n-1}(1-a^2)^{n-1-s}(1-a^2)^s
=\frac{R_l^2\bigl(1+R_l^2(1-2a^2)\bigr)}{(1-R_l^2)^3} \\
& \leq \frac{R_l^2(1+R_l^2)}{(1-R_l^2)^3}
\leq \frac{1}{(1-R_l)^3}.
\end{align*}
Thus,
\begin{align*}
\sum\limits_{j=1}^{N}\bigg(\int_{E_j^1} \sum\limits_{m,n} \frac{ R_l^{2(m+n)}}{\beta_{m,n}}
 \phi^2_{m,n}(\zeta, \xi^j)dS(\zeta) 
&+\int_{E_j^2} \sum\limits_{m,n} \frac{ R_l^{2(m+n)}}{\beta_{m,n}}\psi^2_{m,n}(\zeta, \xi^j)dS(\zeta)\bigg)\\
&\le 4\pi^2 \cdot \frac{4}{(1-R_l)^3}.
 \end{align*}
It follows that $$\sum_{m,n}^\infty |c_{m,n}|^2 \beta_{m,n}\le \frac{4\pi ^2 \rho^2}{M}\sum\limits_{l=1}^{M} \frac{8}{(1-R_l)^3}
\int_{\mathbb{S}} |F_{r/R_{l}}(\zeta)|^2 dS(\zeta).$$

Recall that $r\le R_1^2$, so $r/R_l \le R$.
Hence
$$ \int_\mathbb{S} |F_{r/R_{l}}(\zeta)|^2 dS(\zeta)
 = \sum\limits_{n,m} \bigg(\frac{r}{R_l}\bigg)^{2(m+n)}|a_{m,n}|^2(m+n+1)\frac{m!n!}{2\pi^2(m+n)!} $$
$$\le \sum\limits_{n,m} R^{2(m+n)}|a_{m,n}|^2(m+n+1)\frac{m!n!}{2\pi^2 (m+n)!}
 \le \frac{1}{2\pi^2(1-R^2)}\|f\|^2.$$
We conclude that $$\|f_r - S\|^2\le \frac{16\rho^2 }{(1-R^2)(1-R)^3}\|f\|^2
 \le \frac{16\rho^2 }{(1-R)^4}\|f\|^2 \le (4\sigma)^2\|f\|^2 .$$
 
We now show that the norms of all intermediate partial sums are uniformly bounded by $C\|f\|$. Set
$$
T_{\tilde M}(z) = \frac{1}{M} \sum_{l=1}^{\tilde M} \sum_{j=1}^{N} 
\bigg( \int_{E_j}  F_{r/R_{l}} (\zeta) dS(\zeta) \bigg) k_{w_{l,j}}(z)
$$
and
$$
T_{\tilde M, \tilde N}(z) = \frac{1}{M} \sum_{j=1}^{\tilde N} 
\bigg( \int_{E_j}  F_{r/R_{\tilde M}} (\zeta) dS(\zeta) \bigg) k_{w_{\tilde M, j}}(z),
$$
where $1\le \tilde M\le M$ and $1\le \tilde N \le N$.

First consider the sum $T_{\tilde M}(z)$ over complete spheres.
By the preceding estimates and the lemma, there is a constant $c$ such that for every $1\le \tilde M \le M$ we have
\begin{align*}
    \bigg\| T_{\tilde M}(z)  -
\frac{1}{M} \sum_{l=1}^{\tilde M} \int_ \mathbb{S}  F_{r/R_{l}} (\zeta) k_{R_{l}\zeta}(z) dS(\zeta) 
\bigg\| & = \bigg\| T_{\tilde M}(z) - \frac{\tilde M}{M} f(rz) \bigg\| \\ 
 & \le \frac{c\rho }{(1-R^2)^{1/2}(1-R)^{3/2}} \|f\|.
\end{align*}
Thus $ \|T_{\tilde M} \| \le C\|f\|$ for some constant $C$.
We next estimate the sum $T_{\tilde M, \tilde N}(z)$ over part of a single sphere.
Applying the preceding estimates again, we obtain
$$
\bigg\|  T_{\tilde M, \tilde N}(z) -  
\frac{1}{M} \int_ E  F_{r/R_{\tilde M}} (\zeta) k_{R_{\tilde M}\zeta}(z) dS(\zeta) \bigg\| 
\le  \frac{c\rho }{M(1-R^2)^{1/2}(1-R)^{3/2}} \|f\|,
$$
where $E = \cup_{j=1}^{\tilde N} E_j$ and $c$ is a constant.
Expanding the reproducing kernel in a Taylor series gives
$$
\int_ E  F_{r/R_{\tilde M}} (\zeta) k_{R_{\tilde M}\zeta}(z) dS(\zeta) 
= \sum_{m,n}  d_{m,n} \frac{R_{\tilde M}^{(n+m)}}{\beta_{m,n}} z_1^m z_2^n, 
$$
where
\begin{align*}
|d_{m,n}|^2 = \bigg|\int_ E  F_{r/R_{\tilde M}} (\zeta) \bar \zeta_1^m \bar \zeta_2^n dS(\zeta)\bigg|^2
& \le \bigg(\int_{\mathbb{S}}  |F_{r/R_{\tilde M}} (\zeta)|^2 dS(\zeta)\bigg) \bigg( \int_ \mathbb{S}   |\zeta_1|^{2m} |\zeta_2|^{2n} dS(\zeta)\bigg) \\
&\le \frac{1}{(1-R^2_{\tilde M})}\|f\|^2 \frac{m!n!}{(n+m+1)!}.
\end{align*}

Since $r/R_{\tilde M} \le R$, we have
\begin{align*}
\bigg\| \frac{1}{M}\int_E  F_{r/R_{\tilde M}} (\zeta) k_{R_{\tilde M}\zeta}(z) dS(\zeta) 
\bigg\|^2  \le & \frac{1}{M^2(1-R^2)}  \|f\|^2 \sum\limits_{m,n}\frac{R^{2(m+n)}}{m+n+1} \\
\le &\frac{1}{M^2 (1-R)^2}  \|f\|^2 \le   C \|f\|^2
\end{align*}
for some constant $C$.

To complete the proof, fix $\varepsilon >0$ so that $\gamma =4\sigma +\varepsilon<1$. Given $f\in H^2_2$, choose $R_{k_1}$ so that $\|f_{R_{k_1}}-f\| \le\varepsilon \|f\|$.
Then the function
$$
f_1(z) = f(z) -  S_{k_1}(z)
$$
satisfies $\|f_1\| \le \gamma \|f\|$.

Iterating this procedure, we obtain a sequence of indices $k_p$ and coefficients $c_{k_p, l, j}$ such that
$$
\|f_J\| = \bigg\|f- \sum\limits_{p=1}^{J}\sum_{l=1}^{M_{k_{p}}} \sum_{j=1}^{N_{k_p}}
c_{k_p,l,j}k_{w_{k_p,l,j}}\bigg\| \le \gamma^J \|f\|. 
$$

It remains to show that the series
$$
\sum\limits_{p=1}^{\infty}\sum_{l=1}^{M_{k_{p}}} \sum_{j=1}^{N_{k_p}}
c_{k_p,l,j}k_{w_{k_p,l,j}}
$$
converges to $f$ in $H^2_2$. Indeed, for every $J\in \mathbb{N}$, $1\le \tilde M\le M_{k_J}$, and $1\le n\le N_{k_J}$, we have
$$
\begin{aligned}
\bigg\|f & - \sum_{p=1}^{J-1} \sum_{l=1}^{M_{k_p}}
 \sum\limits_{j=1}^{N_{k_p}}c_{k_p,l,j}k_{w_{k_p,l,j}}  - \sum_{l=1}^{\tilde M-1}
 \sum\limits_{j=1}^{N_{k_J}}c_{k_J,l,j}k_{w_{k_J,l,j}} -
\sum\limits_{j=1}^{n}c_{k_J,\tilde M,j}k_{w_{k_J,\tilde M,j}}\bigg\| \\
& \le \bigg\|f - \sum_{p=1}^{J-1} \sum_{l=1}^{M_{k_p}}
 \sum\limits_{j=1}^{N_{k_p}}c_{k_p,l,j}k_{w_{k_p,l,j}} \bigg\| +
\bigg\| \sum_{l=1}^{\tilde M-1}
 \sum\limits_{j=1}^{N_{k_J}}c_{k_J,l,j}k_{w_{k_J,l,j}}\bigg\| + \bigg\| \sum\limits_{j=1}^{n}c_{k_J,\tilde M,j}k_{w_{k_J,\tilde M,j}}\bigg\| \\
& \le  (1+C_1+C_2) \|f_{J-1}\| \le (1+C_1+C_2)  \gamma^{J-1} \|f\| \to 0, \qquad
J\to\infty.
\end{aligned}
$$

This completes the proof.
\end{proof}

\begin{Remark}
For the frames of Cauchy kernels considered in \cite{ST18}, it is known that the coefficients in the expansion of $f$ with respect to the corresponding representing system cannot be chosen as continuous linear functionals of $f$.
It was shown in \cite{B26} that the discretization method yields a representing system of Cauchy kernels for which the expansion coefficients can be chosen to be continuous linear functionals.
A similar construction gives representing systems of reproducing kernels in Drury--Arveson spaces with a linear choice of coefficients.
\end{Remark} 

\textbf{Acknowledgments.} This work was supported by the Russian Science Foundation under grant No.~24-11-00087.

\clearpage
\printbibliography

\end{document}